\documentclass[11pt,a4paper]{article}
\usepackage[T1]{fontenc}
\usepackage[utf8]{inputenc}
\usepackage{lmodern}
\usepackage[margin=1in]{geometry}
\usepackage{amsmath,amssymb,amsthm}
\usepackage{mathtools}
\usepackage{enumitem}
\usepackage{tikz}
\usepackage[colorlinks=true,linkcolor=blue,citecolor=blue,urlcolor=blue]{hyperref}

\theoremstyle{plain}
\newtheorem{theorem}{Theorem}[section]
\newtheorem{lemma}[theorem]{Lemma}

\newtheorem{corollary}[theorem]{Corollary}
\newtheorem{conjecture}[theorem]{Conjecture}
\theoremstyle{definition}
\newtheorem{definition}[theorem]{Definition}
\theoremstyle{remark}
\newtheorem{remark}[theorem]{Remark}

\newcommand{\K}{\mathbb{K}}
\newcommand{\CC}{\mathbb{C}}
\newcommand{\RR}{\mathbb{R}}
\newcommand{\FF}{\mathbb{F}}
\newcommand{\cS}{\mathcal{S}}

\newcommand{\cD}{\mathcal{D}}
\newcommand{\cX}{\mathcal{X}}
\newcommand{\cY}{\mathcal{Y}}
\newcommand{\cZ}{\mathcal{Z}}
\newcommand{\cR}{\mathcal{R}}
\newcommand{\cV}{\mathcal{V}}
\newcommand{\cW}{\mathcal{W}}
\newcommand{\Ao}{A^{\circ}}
\newcommand{\Bo}{B^{\circ}}
\newcommand{\Co}{C^{\circ}}
\newcommand{\T}{\top}
\DeclareMathOperator{\tr}{tr}
\DeclareMathOperator{\rank}{rank}
\DeclareMathOperator{\rk}{rk}
\DeclareMathOperator{\spn}{span}
\DeclareMathOperator{\Miss}{Miss}

\title{A two-relation inequality and the second neighbourhood conjectures of Seymour and Sullivan}

\author{Jionghua Chang\thanks{Center for Combinatorics and LPMC, Nankai University,
Tianjin 300071, P.R. China. Email: \href{mailto:jchang7@mail.nankai.edu.cn}{\nolinkurl{jchang7@mail.nankai.edu.cn}}.}
\and Yaokun Feng\thanks{Center for Combinatorics and LPMC, Nankai University, and Department of Applied Mathematics, The Hong Kong Polytechnic University, Hong Kong, China. \texttt{1031679547@qq.com}.}
\and Yueyue Zhao\thanks{School of Mathematical Sciences and LPMC, Nankai University and Department of Applied Mathematics,
The Hong Kong Polytechnic University, Hong Kong, China. \texttt{799415027@qq.com}.}}

\date{\today}

\begin{document}
\maketitle

\begin{abstract}
Let $A$ and $B$ be reflexive relations on a finite nonempty set $V$ such that $A\cap B^{\top}=\Delta$, where $\Delta$ is the diagonal of $V\times V$, and let $C=AB\cup BA$. We prove that there exists $v\in V$ such that
\[
|C(v)|+1\geq |A(v)|+|B(v)|.
\]
We also establish a weighted version of this inequality for arbitrary nonnegative vertex weights.

As an application, we prove Sullivan's conjecture that every oriented graph has a vertex whose second out-neighbourhood is at least as large as its in-neighbourhood. The special case $A=B$ yields a new proof of Seymour's second neighbourhood conjecture. The unweighted and weighted inequalities settle two conjectures of Lim.

Our proof combines a minimal counterexample argument with Hall's theorem, a counting argument over the field with two elements, Rado's theorem on independent transversals, and an alternating trace form on pairs of matrices.


\end{abstract}

\section{Introduction}

Throughout the paper, all digraphs are finite and have at least one vertex. An \emph{oriented graph} is a digraph without loops, multiple arcs or directed cycles of length two. Let $D$ be an oriented graph and let $v$ be a vertex of $D$. Let $N^{+}(v)$ and $N^{-}(v)$ denote the sets of out-neighbours and in-neighbours of $v$, respectively. We define
\[
N^{++}(v)=\Bigl(\,\bigcup_{u\in N^{+}(v)}N^{+}(u)\Bigr)\setminus N^{+}(v)
\]
and call this set the \emph{second out-neighbourhood} of $v$. Since $D$ has no directed cycle of length two, $v\notin N^{++}(v)$, so $N^{++}(v)$ is the set of vertices at distance exactly two from $v$. We write $d^{+}(v)$, $d^{-}(v)$ and $d^{++}(v)$ for the sizes of $N^{+}(v)$, $N^{-}(v)$ and $N^{++}(v)$.

Seymour's second neighbourhood conjecture (see \cite{DL}) states that every oriented graph has a vertex $v$ with $d^{++}(v)\ge d^{+}(v)$. A vertex satisfying this inequality is called a \emph{Seymour vertex}. For tournaments the statement was conjectured by Dean~\cite{DL} and proved by Fisher~\cite{Fis}, and Havet and Thomass\'e~\cite{HT} later gave a short proof using median orders. Chen, Shen and Yuster~\cite{CSY} showed that every oriented graph has a vertex $v$ with $d^{++}(v)\ge\gamma d^{+}(v)$, where $\gamma=0.657298\ldots$, and Huang and Peng~\cite{HP} improved the constant to $0.715538$. Further special cases can be found in \cite{FY,Gha,KL}. Very recently, Seymour's conjecture was proved in a preprint of OpenAI~\cite{Ope}, and a short alternative proof was given by Bourneuf, Charbit, Coulomb and Thomass\'e~\cite{BCCT}.

In her survey of problems related to the Caccetta--H\"aggkvist conjecture~\cite{CH}, Sullivan~\cite[Conjecture~6.6]{Sul} proposed the following variant of Seymour's conjecture, in which the out-degree of $v$ is replaced by its in-degree.

\begin{conjecture}\label{conj:sullivan}
Every oriented graph has a vertex $v$ with $d^{++}(v)\ge d^{-}(v)$.
\end{conjecture}

Following \cite{AGGWYZ}, we call a vertex $v$ with $d^{++}(v)\ge d^{-}(v)$ a \emph{Sullivan vertex}. Conjecture~\ref{conj:sullivan} is not obtained from Seymour's conjecture by reversing all arcs, since a Seymour vertex of the reverse of $D$ is a vertex $v$ of $D$ that is at distance exactly two from at least $d^{-}(v)$ vertices. The two conjectures coincide for Eulerian oriented graphs, and each of them implies that every oriented graph on $n$ vertices in which all in-degrees and out-degrees are at least $n/3$ has a directed triangle, which is a special case of the Caccetta--H\"aggkvist conjecture. Every tournament has a Sullivan vertex, since every $2$-king is one~\cite{AGGWYZ}. Conjecture~\ref{conj:sullivan} was also known for local tournaments~\cite{LL}, bipartite tournaments~\cite{LS2}, quasi-transitive oriented graphs~\cite{LS1}, orientations of planar graphs and of triangle-free graphs~\cite{AGGWYZ}, and oriented graphs on $n$ vertices with minimum degree at least $n-3$~\cite{EZ}. Moreover, for every fixed $p<1/2$, asymptotically almost surely every orientation of the random graph $G(n,p)$ has a Sullivan vertex~\cite{EGGK}. Our first main result establishes Conjecture~\ref{conj:sullivan}.

\begin{theorem}\label{thm:sullivan}
Conjecture~\ref{conj:sullivan} is true.
\end{theorem}

We prove Theorem~\ref{thm:sullivan} as a consequence of a more general inequality for pairs of relations. A \emph{relation} on a set $V$ is a subset $A$ of $V\times V$. We write $iAj$ for $(i,j)\in A$, and $A(i)=\{j\in V: iAj\}$ for $i\in V$. The relation $A$ is \emph{reflexive} if it contains the \emph{diagonal} $\Delta=\{(i,i):i\in V\}$. The \emph{transpose} of $A$ is $A^{\T}=\{(j,i):(i,j)\in A\}$, and the \emph{product} of two relations $A$ and $B$ on $V$ is
\[
AB=\{(i,k)\in V\times V:\ iAj \text{ and } jBk \text{ for some } j\in V\},
\]
so that $(AB)(i)=\bigcup_{j\in A(i)}B(j)$. Lim~\cite{Lim} observed that Seymour's conjecture can be stated in this language: if $A$ is a reflexive relation on a finite nonempty set with $A\cap A^{\T}=\Delta$, then $|(AA)(i)|\ge 2|A(i)|-1$ for some $i$. He proposed a generalisation to two relations~\cite[Conjecture~3]{Lim}. Our main result confirms it.

\begin{theorem}\label{thm:main}
Let $A$ and $B$ be reflexive relations on a finite nonempty set $V$ such that $A\cap B^{\T}=\Delta$, and let $C=AB\cup BA$. Then there exists $i\in V$ such that
\[
|C(i)|+1\ge |A(i)|+|B(i)|.
\]
\end{theorem}

The condition $A\cap B^{\T}=\Delta$ is equivalent to saying that no two distinct elements $i,j\in V$ satisfy both $iAj$ and $jBi$. Notice that a pair $(i,j)$ may belong to both $A$ and $B$. Lim~\cite{Lim} proved Theorem~\ref{thm:main} under the additional assumption $A\cup B^{\T}=V\times V$, which corresponds to the case of tournaments, and he showed that the conclusion can fail if $C$ is replaced by $AB$. Taking $A=B$ in Theorem~\ref{thm:main} gives a new proof of Seymour's conjecture (Corollary~\ref{cor:seymour}).

\begin{corollary}[Seymour's second neighbourhood conjecture]\label{cor:seymour}
Every oriented graph has a vertex $v$ with $d^{++}(v)\ge d^{+}(v)$.
\end{corollary}

\begin{proof}
Let $D$ be an oriented graph and set $A(v)=B(v)=\{v\}\cup N^{+}(v)$ for each $v\in V(D)$. Since $D$ has no directed cycle of length two, $A\cap B^{\T}=\Delta$. Moreover, $C(v)=(AA)(v)$ is the disjoint union of $\{v\}$, $N^{+}(v)$ and $N^{++}(v)$. Thus Theorem~\ref{thm:main} gives $2+d^{+}(v)+d^{++}(v)\ge 2(1+d^{+}(v))$ for some $v$, as required.
\end{proof}

To obtain Theorem~\ref{thm:sullivan} we apply Theorem~\ref{thm:main} to the relations given by $A(v)=\{v\}\cup N^{-}(v)$ and $B(v)=V(D)\setminus(N^{+}(v)\cup N^{++}(v))$; see Section~\ref{sec:consequences}.

Theorem~\ref{thm:main} also admits a weighted version, conjectured by Lim~\cite[Conjecture~4]{Lim}. For a function $w\colon V\to\RR_{\ge 0}$ and a set $T\subseteq V$ we write $w(T)=\sum_{i\in T}w(i)$.

\begin{theorem}\label{thm:weighted}
Let $A$, $B$ and $C$ be as in Theorem~\ref{thm:main}, and let $w\colon V\to\RR_{\ge 0}$. Then there exists $i\in V$ such that
\[
w(C(i))+w(i)\ge w(A(i))+w(B(i)).
\]
\end{theorem}

\begin{corollary}\label{cor:weighted-sullivan}
Let $D$ be an oriented graph and let $w\colon V(D)\to\RR_{\ge 0}$. Then $D$ has a vertex $v$ with $w(N^{++}(v))\ge w(N^{-}(v))$.
\end{corollary}

\subsection*{Outline of the proof}

The proof of Theorem~\ref{thm:main} is by contradiction. We consider a counterexample $(A,B)$ on a set $V$ for which $|A|+|B|$ is minimum, and we write $\varepsilon_i=|A(i)|+|B(i)|-|C(i)|-1$, so that $\varepsilon_i\ge 1$ for every $i\in V$. Every element of $C(i)$ can be reached from $i$ by first taking a step in one relation and then a step in the other. Different first steps may, however, lead to the same endpoint. Minimality implies that, whenever pairs are deleted from $A$ and $B$, there is some $i$ for which the number of deleted pairs $(i,j)$ exceeds the number of elements lost from $C(i)$ by at least $\varepsilon_i$ (Lemma~\ref{lem:deletion}). Arguments of this kind, in which a counterexample with the fewest arcs yields inequalities for sets of vertices, were used for Seymour's conjecture by Seacrest~\cite[Lemma~4]{Sea} and in~\cite[Lemma~2.2]{Ope}. Applying Lemma~\ref{lem:deletion} to deletions at a single element $i$, we obtain from Hall's theorem~\cite{Hall} a matching of the elements of $C(i)\setminus\{i\}$ to distinct first steps at $i$ (Lemma~\ref{lem:matching}). The key step is a linear-algebraic analogue of this matching statement: sets of starting elements are replaced by vector spaces (Lemma~\ref{lem:dimension}). All routes from $i$ to the same element contribute the same vector there, so the dimension at that element increases by at most one. This bounds the linear dependencies between the rows of the matrices that we consider next.

In Section~\ref{sec:matrices} we work with matrices that consist of $r\times r$ blocks indexed by $V\times V$, where a block must vanish unless the corresponding pair belongs to a prescribed relation. We take generic matrices $E$ and $F$ with the patterns of $A$ and $B$, and we look for matrices $P$ and $Q$, again with the patterns of $A$ and $B$, such that $PF=QE$. The possible rows of $(P,Q)$ at $i$ form a space of dimension $r(1+\varepsilon_i)$. Using Lemma~\ref{lem:dimension}, a counting argument over the field with two elements and Rado's theorem~\cite{Rado}, we show that for a suitable $r$ these rows can be chosen so that $P$ is invertible (Lemma~\ref{lem:solution}). In Section~\ref{sec:trace} we use the alternating form $\tr(XY'-YX')$ on pairs of matrices. The condition $A\cap B^{\T}=\Delta$ forces this form to vanish on several spaces of pairs, and a comparison of ranks shows that, whenever $(X,Y)$ has the patterns of $A\setminus\Delta$ and $B\setminus\Delta$ and satisfies $XF=YE$, the matrix $XP^{-1}$ is orthogonal, with respect to the trace pairing, to all matrices with the pattern of $C\setminus\Delta$ (Lemma~\ref{lem:kernel}). It follows that adding to $P$ a multiple of such a matrix $X$ with a single nonzero row keeps $P$ invertible. Since $\varepsilon_i\ge 1$, such an $X$ exists for every row. Modifying the rows of $P$ one at a time, we arrive at an invertible matrix that sends a fixed nonzero vector to zero, which is the desired contradiction.

Section~\ref{sec:consequences} contains the deduction of Theorems~\ref{thm:sullivan} and~\ref{thm:weighted} and Corollary~\ref{cor:weighted-sullivan} from Theorem~\ref{thm:main}. Sections~\ref{sec:minimal}, \ref{sec:matrices} and~\ref{sec:trace} contain the proof of Theorem~\ref{thm:main}. We finish with some remarks in Section~\ref{sec:remarks}.

\section{Consequences of the two-relation inequality}\label{sec:consequences}

In this section we fix our notation for relations and deduce Theorems~\ref{thm:sullivan} and~\ref{thm:weighted} and Corollary~\ref{cor:weighted-sullivan} from Theorem~\ref{thm:main}.

\subsection{Relations}

Let $V$ be a finite nonempty set. For a relation $A$ on $V$ we write $|A|$ for the number of ordered pairs in $A$, and we put $\Ao=A\setminus\Delta$, so that $\Ao(i)=A(i)\setminus\{i\}$ for every $i\in V$. We call a pair $(A,B)$ of relations on $V$ \emph{compatible} if $A$ and $B$ are reflexive and $A\cap B^{\T}=\Delta$. Thus Theorem~\ref{thm:main} states that for every compatible pair $(A,B)$ on $V$, with $C=AB\cup BA$, some $i\in V$ satisfies $|C(i)|+1\ge|A(i)|+|B(i)|$. We record several elementary properties that will be used repeatedly.

\begin{lemma}\label{lem:relations}
Let $(A,B)$ be a compatible pair on $V$ and let $C=AB\cup BA$. Then the following hold.
\begin{enumerate}[label=\textup{(\roman*)}]
\item\label{rel:contain} $A\cup B\subseteq C$. In particular, $C$ is reflexive.
\item\label{rel:noloop} Each of the relations $\Ao B$, $A\Bo$, $\Bo A$ and $B\Ao$ is contained in $\Co$.
\item\label{rel:co} $\Co=\Ao B\cup\Bo A$.
\end{enumerate}
\end{lemma}

\begin{proof}
\ref{rel:contain} Let $iAj$. Since $jBj$, we have $(i,j)\in AB$. In the same way, $iBj$ and $jAj$ give $(i,j)\in BA$.

\ref{rel:noloop} Each of the four relations is contained in $AB$ or in $BA$, and hence in $C$. It remains to show that none of them contains a pair $(i,i)$. If $(i,i)\in\Ao B$ or $(i,i)\in A\Bo$, then there is $j\in V$ with $iAj$ and $jBi$, and $j\neq i$ because $(i,j)\in\Ao$ in the first case and $(j,i)\in\Bo$ in the second. Then $(i,j)\in A\cap B^{\T}$ and $i\neq j$, which contradicts compatibility. If $(i,i)\in\Bo A$ or $(i,i)\in B\Ao$, then there is $j\neq i$ with $iBj$ and $jAi$, so $(j,i)\in A\cap B^{\T}$, which is again a contradiction.

\ref{rel:co} By \ref{rel:noloop}, $\Ao B\cup\Bo A\subseteq\Co$. Conversely, let $(i,k)\in\Co$. Suppose first that $(i,k)\in AB$, and let $j\in V$ be such that $iAj$ and $jBk$. If $j\neq i$, then $(i,k)\in\Ao B$. If $j=i$, then $iBk$ and $i\neq k$, so $(i,k)\in\Bo$, and since $kAk$ we get $(i,k)\in\Bo A$. Suppose now that $(i,k)\in BA$, and let $j\in V$ be such that $iBj$ and $jAk$. If $j\neq i$, then $(i,k)\in\Bo A$. If $j=i$, then $(i,k)\in\Ao$, and since $kBk$ we get $(i,k)\in\Ao B$.
\end{proof}

\subsection{Sullivan's conjecture}

\begin{proof}[Proof of Theorem~\ref{thm:sullivan}, assuming Theorem~\ref{thm:main}]
Let $D$ be an oriented graph with vertex set $V$. We define two relations $A$ and $B$ on $V$ by
\[
A(v)=\{v\}\cup N^{-}(v)\qquad\text{and}\qquad B(v)=V\setminus\bigl(N^{+}(v)\cup N^{++}(v)\bigr)
\]
for every $v\in V$. Both relations are reflexive, since $v\notin N^{+}(v)\cup N^{++}(v)$. Let $u,v\in V$ be distinct with $vAu$. Then $u\in N^{-}(v)$, so $v\in N^{+}(u)$ and therefore $v\notin B(u)$. This shows that $A\cap B^{\T}=\Delta$, so $(A,B)$ is a compatible pair. Let $C=AB\cup BA$.

We first show that, for every $v\in V$, Let $w\in N^{+}(v)$. We first show that $w\notin(AB)(v)$, that is, $w\notin B(u)$ for every $u\in A(v)$. If $u=v$, this holds because $w\in N^{+}(v)$. If $u\in N^{-}(v)$, then $u\to v\to w$ is a directed path, where $w\neq u$ because $D$ has no directed cycle of length two. Hence $w\in N^{+}(u)\cup N^{++}(u)$ and $w\notin B(u)$. We next show that $w\notin(BA)(v)$, that is, $w\notin A(u)$ for every $u\in B(v)$. Let $u\in B(v)$. Then $u\neq w$, because $w\in N^{+}(v)$ and $u\notin N^{+}(v)$. If $w\in N^{-}(u)$, then $v\to w\to u$ is a directed path and $u\neq v$, so $u\in N^{+}(v)\cup N^{++}(v)$, contrary to $u\in B(v)$. Hence $w\notin A(u)$, This proves the claim.

Let $v\in V$. By Lemma~\ref{lem:relations}\ref{rel:contain} we have $B(v)\subseteq C(v)$. Since $V\setminus B(v)=N^{+}(v)\cup N^{++}(v)$, the claim gives $C(v)\setminus B(v)\subseteq N^{++}(v)$. Therefore
\[
d^{++}(v)\ge |C(v)|-|B(v)|\qquad\text{for every } v\in V.
\]
By Theorem~\ref{thm:main} there is a vertex $v$ with $|C(v)|+1\ge|A(v)|+|B(v)|$. For this vertex,
\[
d^{++}(v)\ge|C(v)|-|B(v)|\ge|A(v)|-1=d^{-}(v).\qedhere
\]
\end{proof}

\begin{remark}\label{rem:seymour}
Let $D$ be an oriented graph with vertex set $V$, and let $A$ be the relation on $V$ given by $A(v)=\{v\}\cup N^{+}(v)$. Then $(A,A)$ is a compatible pair and $(AA)(v)$ is the disjoint union of $\{v\}$, $N^{+}(v)$ and $N^{++}(v)$. Theorem~\ref{thm:main} with $B=A$ yields a vertex $v$ with $2+d^{+}(v)+d^{++}(v)\ge 2+2d^{+}(v)$, that is, a Seymour vertex.
\end{remark}

\subsection{Weights}

We derive Theorem~\ref{thm:weighted} from Theorem~\ref{thm:main} by adapting Lim's argument~\cite{Lim}, which establishes the equivalence between Seymour's conjecture and its weighted version. The main idea is to replace each element $i$ by $w(i)$ copies.

\begin{proof}[Proof of Theorem~\ref{thm:weighted}, assuming Theorem~\ref{thm:main}]
Suppose first that $w(i)$ is a positive integer for every $i\in V$. Let
\[
V'=\{(i,a):\ i\in V,\ 1\le a\le w(i)\},
\]
and call the elements $(i,a)$ with $1\le a\le w(i)$ the \emph{copies} of $i$. We define a relation $A'$ on $V'$ as follows: $(i,a)A'(j,b)$ if either $(i,a)=(j,b)$, or $i\neq j$ and $iAj$. The relation $B'$ is defined in the same way from $B$. Thus two distinct copies of the same element are related neither in $A'$ nor in $B'$. Both $A'$ and $B'$ are reflexive. If $(i,a)A'(j,b)$ and $(j,b)B'(i,a)$ for distinct elements $(i,a)$ and $(j,b)$ of $V'$, then $i\neq j$, $iAj$ and $jBi$, which is impossible. Hence $(A',B')$ is a compatible pair on $V'$. Let $C'=A'B'\cup B'A'$.

Fix $x=(i,a)\in V'$. By definition, $A'(x)$ consists of $x$ and of all copies of the elements of $\Ao(i)$, so
\[
|A'(x)|=1+w(A(i))-w(i),\qquad\text{and similarly}\qquad |B'(x)|=1+w(B(i))-w(i).
\]
We claim that $C'(x)$ consists of $x$ and of all copies of the elements of $\Co(i)$. First let $(k,b)\in C'(x)$, say $x\,A'\,(j,c)$ and $(j,c)\,B'\,(k,b)$ for some $(j,c)\in V'$. The other case, in which the roles of $A'$ and $B'$ are exchanged, is symmetric. Then $iAj$ and $jBk$, so $k\in C(i)$, and we have to show that $k=i$ implies $(k,b)=x$. Let $k=i$. If $j\neq i$, then $iAj$ and $jBi$, which contradicts the compatibility of $(A,B)$. So $j=i$, and then $x\,A'\,(i,c)$ forces $(i,c)=x$, and $x\,B'\,(i,b)$ forces $(i,b)=x$. Conversely, $x\in C'(x)$ because $C'$ is reflexive. Let $k\in\Co(i)$ and let $(k,b)$ be a copy of $k$. By Lemma~\ref{lem:relations}\ref{rel:co}, $(i,k)\in\Ao B$ or $(i,k)\in\Bo A$. In the first case there is $j\neq i$ with $iAj$ and $jBk$. If $j=k$, then $x\,A'\,(k,b)$ and $(k,b)\,B'\,(k,b)$. If $j\neq k$, then $x\,A'\,(j,1)$ and $(j,1)\,B'\,(k,b)$. In both cases $(k,b)\in C'(x)$. The second case is symmetric. The claim follows, and consequently
\[
|C'(x)|=1+w(C(i))-w(i).
\]
By Theorem~\ref{thm:main}, applied to $(A',B')$, there is $x=(i,a)\in V'$ with $|C'(x)|+1\ge|A'(x)|+|B'(x)|$. Substituting the three counts, we obtain
\[
2+w(C(i))-w(i)\ge 2+w(A(i))+w(B(i))-2w(i),
\]
which is the required inequality at $i$.

If all weights are positive rational numbers, we multiply them by a common denominator. This does not affect the statement, and the previous case applies. Finally, let $w\colon V\to\RR_{\ge 0}$ be arbitrary, and suppose that $w(C(i))+w(i)<w(A(i))+w(B(i))$ for every $i\in V$. Both sides of these finitely many strict inequalities depend continuously on $w$, so the inequalities remain valid for every weight function sufficiently close to $w$, and in particular for one with positive rational values. This contradicts the case that we have already proved.
\end{proof}

\begin{proof}[Proof of Corollary~\ref{cor:weighted-sullivan}]
Let $A$, $B$ and $C$ be the relations defined in the proof of Theorem~\ref{thm:sullivan}. We showed there that $(A,B)$ is a compatible pair and that $B(v)\subseteq C(v)$ and $C(v)\setminus B(v)\subseteq N^{++}(v)$ for every vertex $v$. By Theorem~\ref{thm:weighted} there is a vertex $v$ with $w(C(v))+w(v)\ge w(A(v))+w(B(v))$. Then
\[
w(N^{++}(v))\ge w(C(v))-w(B(v))\ge w(A(v))-w(v)=w(N^{-}(v)).\qedhere
\]
\end{proof}

\section{A minimal counterexample}\label{sec:minimal}

Sections~\ref{sec:minimal}, \ref{sec:matrices} and~\ref{sec:trace} contain the proof of Theorem~\ref{thm:main}. We argue by contradiction and suppose that the theorem is false. Then there is a finite nonempty set $V$ carrying a compatible pair that violates the conclusion of Theorem~\ref{thm:main}. We fix such a set $V$, and among all compatible pairs on $V$ that violate the conclusion we fix one, denoted by $(A,B)$, for which $|A|+|B|$ is minimum. A pair that belongs to both relations is counted both in $|A|$ and in $|B|$. Throughout Sections~\ref{sec:minimal}, \ref{sec:matrices} and~\ref{sec:trace}, the symbols $V$, $A$ and $B$ have this meaning, $n=|V|$ and $C=AB\cup BA$, and all statements are made under the assumption that this counterexample exists. For $i\in V$ and $J\subseteq V$ we put
\[
\varepsilon_i=|A(i)|+|B(i)|-|C(i)|-1\qquad\text{and}\qquad\varepsilon(J)=\sum_{i\in J}\varepsilon_i.
\]
Since $(A,B)$ violates the conclusion of Theorem~\ref{thm:main}, we have $\varepsilon_i\ge 1$ for every $i\in V$.

\subsection{Deleting pairs}

We use the minimality of $(A,B)$ through the following lemma.

\begin{lemma}\label{lem:deletion}
Let $A'\subseteq A$ and $B'\subseteq B$ be reflexive relations with $(A',B')\neq(A,B)$, and let $C'=A'B'\cup B'A'$. Then there exists $i\in V$ such that
\[
|A(i)\setminus A'(i)|+|B(i)\setminus B'(i)|-|C(i)\setminus C'(i)|\ \ge\ \varepsilon_i.
\]
In particular, $A'(i)\neq A(i)$ or $B'(i)\neq B(i)$ for this $i$.
\end{lemma}

\begin{proof}
The relations $A'$ and $B'$ are reflexive and $\Delta\subseteq A'\cap(B')^{\T}\subseteq A\cap B^{\T}=\Delta$, so $(A',B')$ is a compatible pair on $V$. Since $|A'|+|B'|<|A|+|B|$, the minimality of $(A,B)$ implies that $(A',B')$ satisfies the conclusion of Theorem~\ref{thm:main}. Hence there is $i\in V$ with $|C'(i)|+1\ge|A'(i)|+|B'(i)|$. As $C'\subseteq C$, we obtain
\[
|C(i)\setminus C'(i)|=|C(i)|-|C'(i)|\le|C(i)|+1-|A'(i)|-|B'(i)|.
\]
By the definition of $\varepsilon_i$, the right-hand side equals $|A(i)|+|B(i)|-\varepsilon_i-|A'(i)|-|B'(i)|$, which is $|A(i)\setminus A'(i)|+|B(i)\setminus B'(i)|-\varepsilon_i$. This is the required inequality. The last statement follows from $\varepsilon_i\ge 1$.
\end{proof}

\subsection{Slots}

An element of $C(i)$ is the endpoint of a two-step route from $i$, where the two steps use different relations. A first step $iAj$ has to be followed by a step in $B$, and a first step $iBj$ by a step in $A$. To record both the intermediate element and the relation used in the second step, we introduce two copies of $V$.

\begin{figure}[ht]
\centering
\begin{tikzpicture}[x=1cm,y=1cm,
  vtx/.style={circle,draw,inner sep=0pt,minimum size=6mm,font=\small},
  slot/.style={rectangle,draw,rounded corners=2pt,inner sep=3pt,minimum width=11mm,font=\small},
  lab/.style={font=\footnotesize,inner sep=1.5pt,fill=white}]
\node[vtx] (i) at (0,0) {$i$};
\node[slot] (s1j) at (4,2.1) {$(1,j)$};
\node[slot] (s1i) at (4,0.7) {$(1,i)$};
\node[slot] (s2i) at (4,-0.7) {$(2,i)$};
\node[slot] (s2k) at (4,-2.1) {$(2,k)$};
\node[vtx] (yj) at (8,2.1) {$j$};
\node[vtx] (yy) at (8,0.7) {$y$};
\node[vtx] (yi) at (8,-0.7) {$i$};
\node[vtx] (yk) at (8,-2.1) {$k$};
\draw[dashed] (i) -- node[lab,pos=0.55] {$iAj$} (s1j);
\draw[dashed] (i) -- node[lab,pos=0.55] {$iAi$} (s1i);
\draw[dashed] (i) -- node[lab,pos=0.55] {$iBi$} (s2i);
\draw[dashed] (i) -- node[lab,pos=0.55] {$iBk$} (s2k);
\draw (s1j) -- (yj);
\draw (s1j) -- (yy);
\draw (s1i) -- (yi);
\draw (s1i) -- (yk);
\draw (s2i) -- (yi);
\draw (s2i) -- (yj);
\draw (s2k) -- (yk);
\draw (s2k) -- (yy);
\node[font=\footnotesize] at (4,3.0) {slots in $S_i$};
\node[font=\footnotesize] at (8,3.0) {elements of $C(i)$};
\end{tikzpicture}
\caption{The slots of $S_i$ and their neighbours in the slot graph when $A(i)=\{i,j\}$, $B(i)=\{i,k\}$, $B(j)=\{j,y\}$ and $A(k)=\{k,y\}$. The dashed lines indicate the first steps at $i$. Here $C(i)=\{i,j,k,y\}$ and $S_i^{\circ}=\{(1,j),(2,k)\}$, and $y$ is reached through two different slots.}\label{fig:slots}
\end{figure}
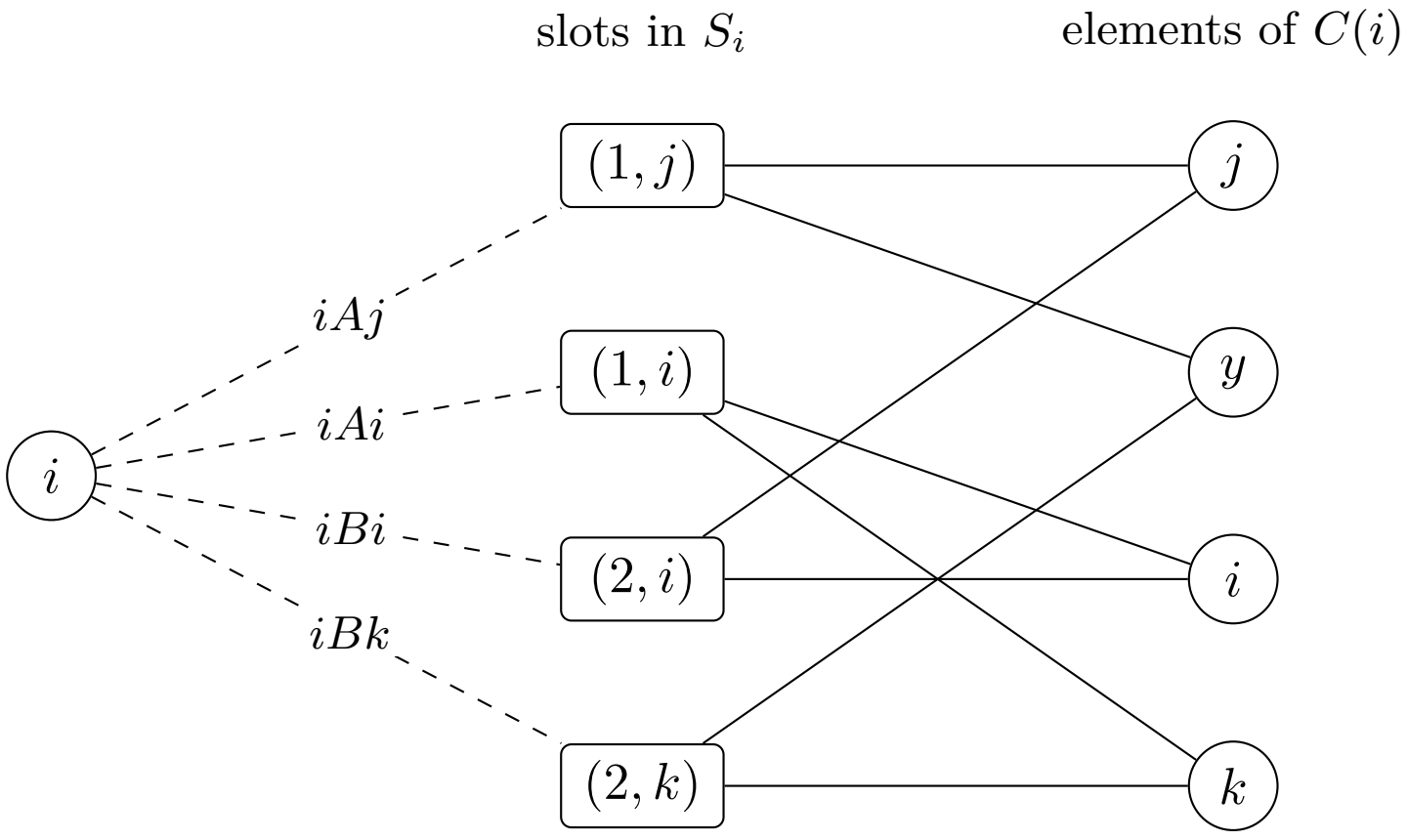

A \emph{slot} is an element of $\cS=\{1,2\}\times V$. The \emph{slot graph} is the bipartite graph with parts $\cS$ and $V$ in which the slot $(1,j)$ is adjacent to the elements of $B(j)$ and the slot $(2,j)$ is adjacent to the elements of $A(j)$. We write $s\sim y$ if the slot $s$ is adjacent to $y\in V$, and for a set $S$ of slots we write $N(S)$ for the set of all $y\in V$ that are adjacent to at least one slot in $S$. Since $A$ and $B$ are reflexive,
\[
(1,y)\sim y\qquad\text{and}\qquad(2,y)\sim y\qquad\text{for every } y\in V.
\]
For $i\in V$ let
\[
S_i=\bigl(\{1\}\times A(i)\bigr)\cup\bigl(\{2\}\times B(i)\bigr)\qquad\text{and}\qquad S_i^{\circ}=\bigl(\{1\}\times\Ao(i)\bigr)\cup\bigl(\{2\}\times\Bo(i)\bigr).
\]
Thus $S_i^{\circ}=S_i\setminus\{(1,i),(2,i)\}$ and $|S_i|=|A(i)|+|B(i)|$. The slots in $S_i$ correspond to the first steps at $i$: the slot $(1,j)\in S_i$ corresponds to the pair $(i,j)$ of $A$, and the slot $(2,j)\in S_i$ to the pair $(i,j)$ of $B$. If $j\in A(i)\cap B(i)$, then $(1,j)$ and $(2,j)$ are two different slots of $S_i$. See Figure~\ref{fig:slots} for an example.

\begin{lemma}\label{lem:slots}
For every $i\in V$ we have $N(S_i)=C(i)$ and $N(S_i^{\circ})=\Co(i)$.
\end{lemma}

\begin{proof}
By the definition of the slot graph,
\[
N(S_i)=\bigcup_{j\in A(i)}B(j)\ \cup\bigcup_{j\in B(i)}A(j)=(AB)(i)\cup(BA)(i)=C(i).
\]
In the same way, $N(S_i^{\circ})=(\Ao B)(i)\cup(\Bo A)(i)$, which equals $\Co(i)$ by Lemma~\ref{lem:relations}\ref{rel:co}.
\end{proof}

We next apply Lemma~\ref{lem:deletion} to a deletion involving pairs with a fixed first coordinate. Recall that, by Hall's theorem~\cite{Hall}, a bipartite graph has a matching covering one of its two parts if and only if every subset $T$ of this part has at least $|T|$ neighbours. Hall's theorem is used in a similar way, to match changes in the sizes of neighbourhoods, in the proof of Seymour's conjecture in~\cite{BCCT}.

\begin{lemma}\label{lem:matching}
Let $i\in V$ and $T\subseteq\Co(i)$. Then at least $|T|$ slots of $S_i^{\circ}$ are adjacent to an element of $T$. Consequently, there is an injective map $\mu\colon\Co(i)\to S_i^{\circ}$ such that $\mu(y)\sim y$ for every $y\in\Co(i)$.
\end{lemma}

\begin{proof}
The second statement follows from the first by Hall's theorem, applied to the subgraph of the slot graph induced by $\Co(i)$ and $S_i^{\circ}$. To prove the first statement we may assume that $T\neq\emptyset$. Let $S_T$ be the set of slots in $S_i^{\circ}$ that are adjacent to at least one element of $T$. By Lemma~\ref{lem:slots}, $S_T\neq\emptyset$. Let
\[
A'=A\setminus\{(i,j):(1,j)\in S_T\}\qquad\text{and}\qquad B'=B\setminus\{(i,j):(2,j)\in S_T\},
\]
and let $C'=A'B'\cup B'A'$. Since $S_T\subseteq S_i^{\circ}$, no loop is deleted, so $A'$ and $B'$ are reflexive, and $(A',B')\neq(A,B)$.

We claim that $C'(i)\cap T=\emptyset$. Suppose that $y\in C'(i)\cap T$. Then there is $j\in V$ such that either $iA'j$ and $jB'y$, or $iB'j$ and $jA'y$. Consider the first case. If $j\neq i$, then $(1,j)\in S_i^{\circ}$, and $(1,j)\sim y$ because $jBy$. Hence $(1,j)\in S_T$, and the pair $(i,j)$ was deleted from $A$, which contradicts $iA'j$. If $j=i$, then $iB'y$, where $y\neq i$ because $y\in\Co(i)$. Hence $(2,y)\in S_i^{\circ}$, and $(2,y)\sim y$. So $(2,y)\in S_T$, and the pair $(i,y)$ was deleted from $B$, which contradicts $iB'y$. The second case is symmetric, and the claim is proved.

Only pairs of the form $(i,j)$ were deleted, so the element given by Lemma~\ref{lem:deletion} must be $i$. The number of deleted pairs is $|S_T|$, and $T\subseteq C(i)\setminus C'(i)$ by the claim. Therefore Lemma~\ref{lem:deletion} gives $|S_T|-|T|\ge\varepsilon_i\ge 1$, and in particular $|S_T|\ge|T|$.
\end{proof}

\subsection{A dimension inequality}

The matchings supplied by Lemma~\ref{lem:matching} need not be disjoint for different elements $i$. We account for this overlap by replacing sets with vector spaces. Let $\K$ be a field and let $J$ be a nonempty subset of $V$. We write $\K^{J}$ for the space of vectors over $\K$ with coordinates indexed by $J$, and $(e_i)_{i\in J}$ for its standard basis. For $T\subseteq J$ we regard $\K^{T}$ as the subspace of $\K^{J}$ spanned by the vectors $e_i$ with $i\in T$, and we let
\[
H(T)=\Bigl\{u\in\K^{T}:\ \sum_{i\in T}u_i=0\Bigr\}.
\]
Thus $\dim H(T)=|T|-1$ if $T\neq\emptyset$, and $H(\emptyset)=\{0\}$. For a slot $s$ and an element $y\in V$ we put
\[
J_s=\{i\in J:\ s\in S_i\}\qquad\text{and}\qquad J^{y}=\{i\in J:\ y\in C(i)\}.
\]
If $s\sim y$ and $s\in S_i$, then $y\in N(S_i)=C(i)$ by Lemma~\ref{lem:slots}. Hence
\[
J_s\subseteq J^{y}\qquad\text{whenever } s\sim y.
\]

\begin{lemma}\label{lem:dimension}
Let $\K$ be a field and let $J$ be a nonempty subset of $V$. For every slot $s$ let $U_s$ be a subspace of $H(J_s)$, and for every $y\in V$ let $W_y=\sum_{s\sim y}U_s$. Then
\[
\sum_{s\in\cS}\dim U_s-\sum_{y\in V}\dim W_y\ \le\ \varepsilon(J).
\]
Moreover, the inequality is strict if $U_s\neq H(J_s)$ for at least one slot $s$.
\end{lemma}

\begin{proof}
Let $\beta_0$ denote the left-hand side of the inequality. We shall enlarge the spaces $U_s$ and $W_y$ step by step until they are equal to $\K^{J_s}$ and $\K^{J^{y}}$, and we shall follow the difference between the sum of the dimensions of the first kind and the sum of the dimensions of the second kind.

An \emph{incidence} is a pair $(i,s)$ with $i\in J$ and $s\in S_i$. Let $\Pi$ be the set of all incidences, and let
\[
\Pi_0=\{(i,(1,i)):\ i\in J\}\cup\{(i,(2,i)):\ i\in J\}.
\]
It is convenient to put $e_y=0$ for $y\in V\setminus J$. For a set $M$ with $\Pi_0\subseteq M\subseteq\Pi$ we define
\begin{align*}
U_s^{M}&=U_s+\spn\{e_i:\ (i,s)\in M\}&&\text{for } s\in\cS,\\
W_y^{M}&=W_y+\K e_y+\spn\{e_i:\ (i,s)\in M\setminus\Pi_0\text{ for some slot } s\sim y\}&&\text{for } y\in V,
\end{align*}
and
\[
\beta(M)=\sum_{s\in\cS}\dim U_s^{M}-\sum_{y\in V}\dim W_y^{M}.
\]
If $(i,s)\in M$, then $i\in J_s$. Hence $U_s^{M}\subseteq\K^{J_s}$. Similarly $W_y^{M}\subseteq\K^{J^{y}}$. Indeed, $W_y\subseteq H(J^{y})$ because $J_s\subseteq J^{y}$ whenever $s\sim y$. If $y\in J$, then $y\in J^{y}$ because $y\in C(y)$. Finally, if $(i,s)\in M$ and $s\sim y$, then $y\in N(S_i)=C(i)$, so $i\in J^{y}$.

\emph{The initial value.} We show that
\[
\beta(\Pi_0)=\beta_0+|J|.
\]
Let $i\in J$ and $s\in\{(1,i),(2,i)\}$. Then $U_s^{\Pi_0}=U_s+\K e_i$, and $e_i\notin U_s$ because every vector in $H(J_s)$ has coordinate sum zero. For the slots $s=(1,j)$ and $s=(2,j)$ with $j\notin J$ we have $U_s^{\Pi_0}=U_s$. Hence $\sum_{s}\dim U_s^{\Pi_0}=\sum_{s}\dim U_s+2|J|$. Similarly, $W_y^{\Pi_0}=W_y+\K e_y$, and $e_y\notin W_y$ for $y\in J$ because $W_y\subseteq H(J^{y})$. Hence $\sum_{y}\dim W_y^{\Pi_0}=\sum_{y}\dim W_y+|J|$.

\emph{Missing incidences.} Let $\Pi_0\subseteq M\subseteq\Pi$. We say that an incidence $(i,s)$ is \emph{missing} if $e_i\notin U_s^{M}$, and we write $\Miss(M)$ for the set of missing incidences. Clearly $\Miss(M)\cap M=\emptyset$. We delete from $A$ and $B$ the pairs that correspond to the missing incidences, that is, we let
\[
A_M=A\setminus\{(i,j):\ (i,(1,j))\in\Miss(M)\}\qquad\text{and}\qquad B_M=B\setminus\{(i,j):\ (i,(2,j))\in\Miss(M)\},
\]
and $C_M=A_MB_M\cup B_MA_M$. Since $\Pi_0\subseteq M$, no loop is deleted, so $A_M$ and $B_M$ are reflexive. Note also that pairs $(i,j)$ are deleted only for $i\in J$.

\emph{Claim A. Let $\Pi_0\subseteq M\subseteq\Pi$. Then $e_i\in W_y^{M}$ for all $i\in J$ and $y\in C_M(i)$.}

To prove Claim~A, we first consider an element $i\in J$ and a pair $(i,y)$ that belongs to $A_M$ or to $B_M$. Let $s=(1,y)$ if $(i,y)\in A_M$, and $s=(2,y)$ otherwise. Then $(i,s)$ is an incidence that is not missing, so $e_i\in U_s^{M}$. We show that $U_s^{M}\subseteq W_y^{M}$. First, $U_s\subseteq W_y$ because $s\sim y$. Now let $(h,s)\in M$. If $(h,s)\in\Pi_0$, then $h=y$, and $e_y\in W_y^{M}$ by definition. If $(h,s)\in M\setminus\Pi_0$, then $e_h\in W_y^{M}$ by definition, again because $s\sim y$. Hence
\[
e_i\in W_y^{M}\qquad\text{whenever } i\in J \text{ and } (i,y)\in A_M\cup B_M.
\]
Now let $i\in J$ and $y\in C_M(i)$ be arbitrary. Then there is $j\in V$ such that either $(i,j)\in A_M$ and $(j,y)\in B_M$, or $(i,j)\in B_M$ and $(j,y)\in A_M$. Let $s=(1,j)$ in the first case and $s=(2,j)$ in the second. In both cases $(i,s)$ is an incidence that is not missing, so $e_i\in U_s^{M}$, and $s\sim y$. We show again that $U_s^{M}\subseteq W_y^{M}$. As before, $U_s\subseteq W_y$, and $e_h\in W_y^{M}$ for every $(h,s)\in M\setminus\Pi_0$. If $(h,s)\in\Pi_0$, then $h=j$ and $j\in J$. Since $(j,y)\in A_M\cup B_M$, the case treated first shows that $e_j\in W_y^{M}$. This proves Claim~A.

\emph{Claim B. Let $\Pi_0\subseteq M\subseteq\Pi$ and suppose that $\Miss(M)\neq\emptyset$. Then there is a set $M'$ with $M\subsetneq M'\subseteq\Pi$ and $\beta(M')\ge\beta(M)+1$.}

To prove Claim~B, note that $(A_M,B_M)\neq(A,B)$. By Lemma~\ref{lem:deletion} there is $i\in V$ such that
\[
|A(i)\setminus A_M(i)|+|B(i)\setminus B_M(i)|-|C(i)\setminus C_M(i)|\ \ge\ \varepsilon_i,
\]
and at least one pair $(i,j)$ was deleted, so $i\in J$. Let $S^{*}$ be the set of slots $s$ with $(i,s)\in\Miss(M)$. Then $|S^{*}|=|A(i)\setminus A_M(i)|+|B(i)\setminus B_M(i)|\ge 1$. Let
\[
M'=M\cup\{(i,s):\ s\in S^{*}\}.
\]
For $s\in S^{*}$ we have $U_s^{M'}=U_s^{M}+\K e_i$ and $e_i\notin U_s^{M}$, so the dimension increases by one. For $s\notin S^{*}$ we have $U_s^{M'}=U_s^{M}$. Hence
\[
\sum_{s\in\cS}\dim U_s^{M'}=\sum_{s\in\cS}\dim U_s^{M}+|S^{*}|.
\]
The new incidences do not belong to $\Pi_0$. Hence, for $y\in V$, we have $W_y^{M'}=W_y^{M}+\K e_i$ if $y\in N(S^{*})$, and $W_y^{M'}=W_y^{M}$ otherwise. In the first case the dimension increases by at most one, and it does not increase if $y\in C_M(i)$, because then $e_i\in W_y^{M}$ by Claim~A. Since $N(S^{*})\subseteq N(S_i)=C(i)$, the dimension can increase only for $y\in C(i)\setminus C_M(i)$. Hence
\[
\sum_{y\in V}\dim W_y^{M'}\le\sum_{y\in V}\dim W_y^{M}+|C(i)\setminus C_M(i)|.
\]
Altogether $\beta(M')-\beta(M)\ge|S^{*}|-|C(i)\setminus C_M(i)|\ge\varepsilon_i\ge 1$, which proves Claim~B.

\emph{Conclusion.} Starting with $M=\Pi_0$, we apply Claim~B as long as there is a missing incidence. Since $\Pi$ is finite, this process stops with a set $M_{\infty}$ such that $\Pi_0\subseteq M_{\infty}\subseteq\Pi$, $\Miss(M_{\infty})=\emptyset$ and $\beta(M_{\infty})\ge\beta(\Pi_0)$. Moreover, $\beta(M_{\infty})>\beta(\Pi_0)$ if $\Miss(\Pi_0)\neq\emptyset$.

Since no incidence is missing for $M_{\infty}$, we have $e_i\in U_s^{M_{\infty}}$ for every slot $s$ and every $i\in J_s$, so $U_s^{M_{\infty}}=\K^{J_s}$. Furthermore $A_{M_{\infty}}=A$, $B_{M_{\infty}}=B$ and $C_{M_{\infty}}=C$, so Claim~A shows that $e_i\in W_y^{M_{\infty}}$ for every $y\in V$ and every $i\in J^{y}$. Hence $W_y^{M_{\infty}}=\K^{J^{y}}$. Counting the pairs $(i,s)$ with $i\in J$ and $s\in S_i$, and the pairs $(i,y)$ with $i\in J$ and $y\in C(i)$, in two ways, we get
\[
\beta(M_{\infty})=\sum_{s\in\cS}|J_s|-\sum_{y\in V}|J^{y}|=\sum_{i\in J}\bigl(|S_i|-|C(i)|\bigr)=\sum_{i\in J}(1+\varepsilon_i)=|J|+\varepsilon(J).
\]
Therefore
\[
\beta_0+|J|=\beta(\Pi_0)\le\beta(M_{\infty})=|J|+\varepsilon(J),
\]
which gives $\beta_0\le\varepsilon(J)$.

Finally, suppose that $U_s\neq H(J_s)$ for some slot $s$. Then $J_s\neq\emptyset$ and $\dim U_s\le|J_s|-2$. Since $\dim U_s^{\Pi_0}\le\dim U_s+1<|J_s|$, there is $i\in J_s$ with $e_i\notin U_s^{\Pi_0}$. Thus $\Miss(\Pi_0)\neq\emptyset$, so $\beta(M_{\infty})>\beta(\Pi_0)$ and $\beta_0<\varepsilon(J)$.
\end{proof}

\section{Block matrices}\label{sec:matrices}

\subsection{Conventions}

Let $r$ be a positive integer and let $m=nr$. The value of $r$ will be fixed in Lemma~\ref{lem:choice}. Let $\K$ be a field. We will use both the complex field $\CC$ and the field $\FF_2$ with two elements. We write $[r]=\{1,\dots,r\}$ and consider $m\times m$ matrices over $\K$ whose rows and columns are indexed by $V\times[r]$. For such a matrix $X$ and $i,j\in V$, the \emph{block} $X_{ij}$ is the $r\times r$ submatrix of $X$ with rows $\{i\}\times[r]$ and columns $\{j\}\times[r]$. A row $(i,a)\in V\times[r]$ is said to lie in \emph{block row} $i$. For a relation $\Gamma$ on $V$ we say that $X$ is \emph{supported on} $\Gamma$ if $X_{ij}=0$ for all $(i,j)\notin\Gamma$. The blocks $X_{ij}$ with $(i,j)\in\Gamma$ are arbitrary and may also be zero. Since $(XY)_{ik}=\sum_{j\in V}X_{ij}Y_{jk}$, we have the following rule: if $X$ is supported on $\Gamma$ and $Y$ is supported on $\Gamma'$, then $XY$ is supported on $\Gamma\Gamma'$. A matrix supported on a relation that is disjoint from $\Delta$ has zero diagonal blocks, and hence trace zero. We write $I_m$ and $I_r$ for the identity matrices of orders $m$ and $r$.

We also use row vectors. Let $\K^{V\times[r]}$ be the space of row vectors over $\K$ with coordinates indexed by $V\times[r]$. For $T\subseteq V$ we say that such a vector is \emph{supported on} $T$ if its coordinates outside $T\times[r]$ vanish, and we write $\K^{T\times[r]}$ for the space of these vectors. Similarly, $\K^{\cS\times[r]}$ is the space of row vectors with coordinates indexed by $\cS\times[r]$, and such a vector is \emph{supported on} a set $S$ of slots if its coordinates outside $S\times[r]$ vanish. Every $\ell\in\K^{\cS\times[r]}$ is written as $\ell=(\ell^{1},\ell^{2})$ with $\ell^{1},\ell^{2}\in\K^{V\times[r]}$, where $\ell^{1}$ consists of the coordinates of $\ell$ at the slots $(1,j)$ and $\ell^{2}$ of those at the slots $(2,j)$. Thus $\ell$ is supported on $S_i$ if and only if $\ell^{1}$ is supported on $A(i)$ and $\ell^{2}$ is supported on $B(i)$.

Let $E$ and $F$ be $m\times m$ matrices over $\K$ such that $E$ is supported on $A$ and $F$ is supported on $B$. We say for short that the pair $(E,F)$ is \emph{supported on} $(A,B)$. The entries of the blocks $E_{ij}$ with $iAj$ and of the blocks $F_{ij}$ with $iBj$ are called the \emph{free entries} of $(E,F)$. There are $r^{2}(|A|+|B|)$ of them. Let $G=G(E,F)$ be the matrix with rows indexed by $\cS\times[r]$ and columns indexed by $V\times[r]$ that is given by
\[
G_{((1,j),a),(y,b)}=F_{(j,a),(y,b)}\qquad\text{and}\qquad G_{((2,j),a),(y,b)}=-E_{(j,a),(y,b)}
\]
for $j,y\in V$ and $a,b\in[r]$. In other words, $G$ consists of $F$ on top of $-E$, and
\[
\ell G=\ell^{1}F-\ell^{2}E\qquad\text{for every } \ell=(\ell^{1},\ell^{2})\in\K^{\cS\times[r]}.
\]
The block $F_{jy}$ vanishes unless $jBy$, that is, unless $(1,j)\sim y$, and the block $E_{jy}$ vanishes unless $jAy$, that is, unless $(2,j)\sim y$. Hence
\[
G_{(s,a),(y,b)}=0\qquad\text{unless } s\sim y,
\]
and the entries $G_{(s,a),(y,b)}$ with $s\sim y$ are, up to sign, exactly the free entries of $(E,F)$, each of them occurring once. In particular, if $\ell$ is supported on a set $S$ of slots, then $\ell G$ is supported on $N(S)$.

For two $m\times m$ matrices $X$ and $Y$ and a row $\alpha\in V\times[r]$ we write $(X,Y)_{\alpha}\in\K^{\cS\times[r]}$ for the row vector whose first half is the row $\alpha$ of $X$ and whose second half is the row $\alpha$ of $Y$. Then
\[
\text{the row } \alpha \text{ of } XF-YE \text{ is equal to } (X,Y)_{\alpha}\,G.
\]
Moreover, $X$ is supported on $A$ and $Y$ is supported on $B$ if and only if $(X,Y)_{\alpha}$ is supported on $S_i$ for every $i\in V$ and every row $\alpha$ in block row $i$. The same holds with $\Ao$, $\Bo$ and $S_i^{\circ}$ in place of $A$, $B$ and $S_i$.

\subsection{Generic pairs}

In this subsection $\K=\CC$. We say that a property holds \emph{generically} for pairs $(E,F)$ of complex matrices supported on $(A,B)$ if there is a nonzero polynomial $p$ in the free entries, with complex coefficients, such that every pair $(E,F)$ with $p(E,F)\neq 0$ has the property. If finitely many properties hold generically, then they hold generically simultaneously, as one sees by multiplying the corresponding polynomials. Since a nonzero polynomial over $\CC$ does not vanish everywhere, there is then a pair that has all these properties.

Let
\[
\cX=\{(X,Y):\ X \text{ is supported on } \Ao \text{ and } Y \text{ is supported on } \Bo\}
\]
and let $\cZ$ be the space of all matrices supported on $\Co$, where all matrices are complex $m\times m$ matrices. Let $(E,F)$ be a pair of complex matrices supported on $(A,B)$. By Lemma~\ref{lem:relations}\ref{rel:noloop} and the rule for products, $XF$ is supported on $\Ao B\subseteq\Co$ and $YE$ is supported on $\Bo A\subseteq\Co$ for every $(X,Y)\in\cX$. Hence the pair $(E,F)$ defines a linear map
\[
\Phi\colon\cX\to\cZ,\qquad\Phi(X,Y)=XF-YE.
\]
For $i\in V$ let
\[
L_i=\{\ell\in\CC^{\cS\times[r]}:\ \ell \text{ is supported on } S_i \text{ and } \ell G=0\}.
\]
By the remarks above, a pair $(P,Q)$ supported on $(A,B)$ satisfies $PF=QE$ if and only if $(P,Q)_{\alpha}\in L_i$ for every $i\in V$ and every row $\alpha$ in block row $i$.

The next lemma uses the connection between matchings and the ranks of matrices with prescribed zero patterns, originating in work of Edmonds~\cite{Edm}. Matching theory and linear algebra are also combined in the proof of Seymour's conjecture in~\cite{Ope}.

\begin{lemma}\label{lem:generic}
Let $r\ge 1$. The following hold generically for the pairs $(E,F)$ of complex matrices supported on $(A,B)$.
\begin{enumerate}[label=\textup{(\roman*)}]
\item\label{gen:inv} The matrix $E$ is invertible, and $E_{ii}$ is invertible for every $i\in V$.
\item\label{gen:rows} For every $i\in V$, the vectors $\ell G$ with $\ell$ supported on $S_i^{\circ}$ are exactly the vectors of $\CC^{\Co(i)\times[r]}$.
\item\label{gen:onto} The map $\Phi$ is onto. Consequently $\dim\ker\Phi=\dim\cX-\dim\cZ$.
\item\label{gen:dim} For every $i\in V$ we have $\dim L_i=r(1+\varepsilon_i)$.
\end{enumerate}
\end{lemma}

\begin{proof}
\ref{gen:inv} The product of $\det E$ and of the determinants $\det E_{ii}$, $i\in V$, is a polynomial in the free entries. It is not the zero polynomial, because it takes the value $1$ at $E=I_m$, and $I_m$ is supported on $A$.

\ref{gen:rows} Let $i\in V$. If $\ell$ is supported on $S_i^{\circ}$, then $\ell G$ is supported on $N(S_i^{\circ})=\Co(i)$ by Lemma~\ref{lem:slots}. For the converse, let $\mu\colon\Co(i)\to S_i^{\circ}$ be the injective map given by Lemma~\ref{lem:matching}, and let $G_i$ be the square submatrix of $G$ with rows $(\mu(y),a)$ and columns $(y,a)$, where $y\in\Co(i)$ and $a\in[r]$. Since $\mu(y)\sim y$, the entry of $G$ in row $(\mu(y),a)$ and column $(y,a)$ is a free entry of $F$ or the negative of a free entry of $E$. As $\mu$ is injective, these are distinct free entries for distinct pairs $(y,a)$. We give them values such that the corresponding entries of $G$ are equal to $1$, and we give all other free entries the value $0$. Then $G_i$ becomes an identity matrix. Hence $\det G_i$ is a nonzero polynomial in the free entries. If $\det G_i\neq 0$, then the rows of $G$ indexed by $\mu(\Co(i))\times[r]$, which vanish outside the columns $\Co(i)\times[r]$, span $\CC^{\Co(i)\times[r]}$. Thus \ref{gen:rows} holds whenever $\prod_{i\in V}\det G_i\neq 0$.

\ref{gen:onto} Suppose that \ref{gen:rows} holds, and let $Z\in\cZ$. For every $i\in V$ and every row $\alpha$ in block row $i$, the row $\alpha$ of $Z$ belongs to $\CC^{\Co(i)\times[r]}$, so by \ref{gen:rows} it equals $\ell_{\alpha}G$ for some $\ell_{\alpha}$ supported on $S_i^{\circ}$. Let $X$ and $Y$ be the matrices with $(X,Y)_{\alpha}=\ell_{\alpha}$ for every row $\alpha$. Then $(X,Y)\in\cX$ and $\Phi(X,Y)=Z$.

\ref{gen:dim} Suppose that \ref{gen:inv} and \ref{gen:rows} hold, and let $i\in V$. The vectors supported on $S_i$ form a space of dimension $r|S_i|$, and $\ell\mapsto\ell G$ maps this space into $\CC^{C(i)\times[r]}$ by Lemma~\ref{lem:slots}. We show that this map is onto. Let $x\in\CC^{C(i)\times[r]}$. Since $E_{ii}$ is invertible, there is a vector $\ell'$ supported on the single slot $(2,i)$ such that the coordinates of $\ell'G$ in $\{i\}\times[r]$ agree with those of $x$. The vector $\ell'G$ is a combination of rows of $-E$ in block row $i$, so it is supported on $A(i)\subseteq C(i)$. Hence $x-\ell'G$ is supported on $\Co(i)$, and by \ref{gen:rows} it equals $\ell''G$ for some $\ell''$ supported on $S_i^{\circ}$. Then $(\ell'+\ell'')G=x$. Since $L_i$ is the kernel of this map, we obtain
\[
\dim L_i=r|S_i|-r|C(i)|=r\bigl(|A(i)|+|B(i)|-|C(i)|\bigr)=r(1+\varepsilon_i).\qedhere
\]
\end{proof}

\subsection{Sums of the spaces \texorpdfstring{$L_i$}{L\_i}}

For different elements $i$, the spaces $L_i$ lie in the same ambient space $\CC^{\cS\times[r]}$ and may therefore intersect. This can happen because distinct elements of $V$ may use the same slots. We need a lower bound for the dimension of their sums. We first rewrite the linear dependencies between vectors of different spaces $L_i$ in terms of the spaces $H(J_s)$ of Lemma~\ref{lem:dimension}.

\begin{definition}\label{def:dependence}
Let $\K$ be a field, let $(E,F)$ be a pair of $m\times m$ matrices over $\K$ supported on $(A,B)$, let $G=G(E,F)$, and let $J$ be a nonempty subset of $V$. A \emph{$J$-array} is a family $h=(h_{s,a})_{s\in\cS,\,a\in[r]}$ of vectors $h_{s,a}\in H(J_s)\subseteq\K^{J}$. The \emph{dependence space} $\cD_J(E,F)$ is the space of all $J$-arrays $h$ such that
\[
\sum_{s\sim y}\ \sum_{a\in[r]}G_{(s,a),(y,b)}\,h_{s,a}=0\qquad\text{for all } y\in V \text{ and } b\in[r],
\]
where the first sum is over all slots $s$ adjacent to $y$.
\end{definition}

\begin{lemma}\label{lem:sum}
Let $(E,F)$ be a pair of complex matrices supported on $(A,B)$ and let $J$ be a nonempty subset of $V$. Then
\[
\dim\sum_{i\in J}L_i=\sum_{i\in J}\dim L_i-\dim\cD_J(E,F).
\]
\end{lemma}

\begin{proof}
Consider the linear map that sends a family $(\ell_i)_{i\in J}$ with $\ell_i\in L_i$ to the sum $\sum_{i\in J}\ell_i$. Its image is $\sum_{i\in J}L_i$ and its domain has dimension $\sum_{i\in J}\dim L_i$. It therefore suffices to show that its kernel is isomorphic to $\cD_J(E,F)$.

Let $(\ell_i)_{i\in J}$ be any family of vectors of $\CC^{\cS\times[r]}$. For $s\in\cS$ and $a\in[r]$ let $h_{s,a}\in\CC^{J}$ be the vector whose coordinate at $i\in J$ is the coordinate of $\ell_i$ at $(s,a)$. This defines a linear bijection between such families and the families $(h_{s,a})$ of vectors of $\CC^{J}$. Under this bijection the following holds. Every $\ell_i$ is supported on $S_i$ if and only if every $h_{s,a}$ vanishes outside $J_s$. The sum $\sum_{i\in J}\ell_i$ is zero if and only if every $h_{s,a}$ has coordinate sum zero. Finally, for $y\in V$ and $b\in[r]$, the coordinate at $i\in J$ of the vector $\sum_{s\in\cS}\sum_{a\in[r]}G_{(s,a),(y,b)}h_{s,a}$ is the coordinate of $\ell_iG$ at $(y,b)$, and the terms with $s\not\sim y$ vanish. Hence $\ell_iG=0$ for all $i\in J$ if and only if $(h_{s,a})$ satisfies the equations of Definition~\ref{def:dependence}. Altogether, $(\ell_i)_{i\in J}$ lies in the kernel if and only if $(h_{s,a})$ belongs to $\cD_J(E,F)$.
\end{proof}

We bound the dimension of $\cD_J(E,F)$ for generic pairs $(E,F)$ by first working over the field $\FF_2$. Over this field, we choose the free entries independently and uniformly, and then estimate the expected number of elements of $\cD_J(E,F)$. Lemma~\ref{lem:dimension} shows that the main contribution comes from the arrays that span all the spaces $H(J_s)$, and this contribution has the right size. The remaining arrays are negligible if $r$ is large.

\begin{lemma}\label{lem:choice}
There is a positive integer $r$ such that, generically for the pairs $(E,F)$ of complex matrices supported on $(A,B)$,
\[
\dim\cD_J(E,F)\le r\,\varepsilon(J)\qquad\text{for every nonempty } J\subseteq V.
\]
\end{lemma}

\begin{proof}
\emph{The choice of $r$.} For a nonempty set $J\subseteq V$, let $\kappa_J$ be the number of families $(U_s)_{s\in\cS}$ in which every $U_s$ is a subspace of $H(J_s)\subseteq\FF_2^{J}$. This number is finite and does not depend on $r$. Let $\kappa$ be the maximum of $\kappa_J$ over all nonempty $J\subseteq V$, and let $r$ be a positive integer with $2^{r}>\kappa$.

\emph{Counting over $\FF_2$.} Fix a nonempty set $J\subseteq V$. We show that there is a pair $(E^{J},F^{J})$ of matrices over $\FF_2$ supported on $(A,B)$ such that
\[
\dim\cD_J(E^{J},F^{J})\le r\,\varepsilon(J).
\]
Let $(E,F)$ be a random pair of matrices over $\FF_2$ supported on $(A,B)$, obtained by choosing the free entries independently and uniformly from $\FF_2$. For a $J$-array $h$ over $\FF_2$, let
\[
U_s(h)=\spn\{h_{s,a}:\ a\in[r]\}\qquad\text{and}\qquad W_y(h)=\sum_{s\sim y}U_s(h)
\]
for $s\in\cS$ and $y\in V$. We first claim that
\[
\Pr\bigl[h\in\cD_J(E,F)\bigr]=2^{-r\sum_{y\in V}\dim W_y(h)}.
\]
Fix $y\in V$ and $b\in[r]$. The coefficients $G_{(s,a),(y,b)}$ with $s\sim y$ and $a\in[r]$ are distinct free entries, so they are independent and uniformly distributed. The vectors $h_{s,a}$ with $s\sim y$ and $a\in[r]$ span $W_y(h)$. Thus the left-hand side of the equation of Definition~\ref{def:dependence} for $(y,b)$ is the image of a uniformly distributed vector of coefficients under a linear map onto $W_y(h)$. All fibres of such a map have the same size, so this image is uniformly distributed on $W_y(h)$, and it is zero with probability $2^{-\dim W_y(h)}$. The equations for different pairs $(y,b)$ involve disjoint sets of free entries, namely the entries in different columns of $G$. Hence the corresponding events are independent, and the claim follows by multiplying over all $y\in V$ and $b\in[r]$.

Now let $(U_s)_{s\in\cS}$ be a family of subspaces $U_s\subseteq H(J_s)$, and let $W_y=\sum_{s\sim y}U_s$. If $h$ is a $J$-array with $U_s(h)=U_s$ for every $s$, then $h_{s,a}\in U_s$ for all $s$ and $a$. Hence there are at most $2^{r\sum_{s}\dim U_s}$ such arrays, and each of them satisfies $W_y(h)=W_y$ for every $y$. By the claim, the expected number of these arrays that belong to $\cD_J(E,F)$ is at most
\[
2^{\,r\left(\sum_{s\in\cS}\dim U_s-\sum_{y\in V}\dim W_y\right)}.
\]
We apply Lemma~\ref{lem:dimension} with $\K=\FF_2$. For the family with $U_s=H(J_s)$ for every $s$, the exponent is at most $r\varepsilon(J)$. For every other family the inequality of Lemma~\ref{lem:dimension} is strict, and since both sides are integers, the exponent is at most $r(\varepsilon(J)-1)$. There are at most $\kappa-1$ other families. Summing over all families, we see that the expected number of elements of $\cD_J(E,F)$ is at most
\[
2^{r\varepsilon(J)}+(\kappa-1)\,2^{r(\varepsilon(J)-1)}<2^{r\varepsilon(J)}+2^{r}\cdot 2^{r(\varepsilon(J)-1)}=2^{r\varepsilon(J)+1}.
\]
Hence there is a pair $(E^{J},F^{J})$ for which $\cD_J(E^{J},F^{J})$ has fewer than $2^{r\varepsilon(J)+1}$ elements. Since the number of elements of a vector space over $\FF_2$ is $2$ to the power of its dimension, this pair is as required.

\emph{From $\FF_2$ to $\CC$.} Let $\K$ be $\FF_2$ or $\CC$, and let $(E,F)$ be a pair of matrices over $\K$ supported on $(A,B)$. For every slot $s$ with $J_s\neq\emptyset$ we fix an element $i_s\in J_s$, not depending on $\K$. The vectors $e_i-e_{i_s}$ with $i\in J_s\setminus\{i_s\}$ form a basis of $H(J_s)$. Hence a $J$-array $h$ is described by its coordinates $c_{s,a,i}\in\K$, where $s\in\cS$, $a\in[r]$ and $i\in J_s\setminus\{i_s\}$, through
\[
h_{s,a}=\sum_{i\in J_s\setminus\{i_s\}}c_{s,a,i}\,(e_i-e_{i_s}).
\]
The number of coordinates is $r\eta$, where $\eta=\sum_{s\in\cS}\dim H(J_s)$ does not depend on $\K$. The array $h$ belongs to $\cD_J(E,F)$ if and only if, for all $y\in V$, $b\in[r]$ and $k\in J$, the coordinate at $k$ of the vector in Definition~\ref{def:dependence} is zero. This is a system of homogeneous linear equations in the unknowns $c_{s,a,i}$. In the equation for $(y,b,k)$, the coefficient of $c_{s,a,i}$ is $G_{(s,a),(y,b)}$ if $s\sim y$ and $k=i$, it is $-G_{(s,a),(y,b)}$ if $s\sim y$ and $k=i_s$, and it is $0$ otherwise. Let $\Theta(E,F)$ be the matrix of this system. Each of its entries is $0$, a free entry of $(E,F)$, or the negative of a free entry, and
\[
\dim\cD_J(E,F)=r\eta-\rank\Theta(E,F).
\]

Let $q=r\eta-r\varepsilon(J)$. If $q\le 0$, then $\dim\cD_J(E,F)\le r\eta\le r\varepsilon(J)$ for every pair $(E,F)$, and there is nothing to prove for this $J$. Suppose that $q>0$. For the pair $(E^{J},F^{J})$ over $\FF_2$ found above, $\Theta(E^{J},F^{J})$ has rank at least $q$, so we can choose $q$ rows and $q$ columns such that the corresponding $q\times q$ submatrix has nonzero determinant in $\FF_2$. We take the same rows and columns in the matrix $\Theta$ whose entries are regarded as polynomials with integer coefficients in the free entries, and we let $p_J$ be the determinant of this submatrix. Then $p_J$ is a polynomial with integer coefficients. Reducing its coefficients modulo $2$ and substituting the free entries of $(E^{J},F^{J})$, we obtain the determinant computed over $\FF_2$, which is not zero. Hence $p_J$ is not the zero polynomial. For every pair $(E,F)$ of complex matrices supported on $(A,B)$ with $p_J(E,F)\neq 0$ we have $\rank\Theta(E,F)\ge q$, and therefore $\dim\cD_J(E,F)\le r\varepsilon(J)$.

The product of the polynomials $p_J$ over all nonempty sets $J\subseteq V$ with $r\eta>r\varepsilon(J)$ is a nonzero polynomial, and the bound holds for every $J$ whenever this product does not vanish at $(E,F)$.
\end{proof}

\begin{corollary}\label{cor:sum}
Let $r$ be as in Lemma~\ref{lem:choice}. Then, generically for the pairs $(E,F)$ of complex matrices supported on $(A,B)$,
\[
\dim\sum_{i\in J}L_i\ \ge\ r|J|\qquad\text{for every nonempty } J\subseteq V.
\]
\end{corollary}

\begin{proof}
Suppose that $(E,F)$ satisfies the conclusions of Lemma~\ref{lem:generic}\ref{gen:dim} and of Lemma~\ref{lem:choice}. By Lemma~\ref{lem:sum},
\[
\dim\sum_{i\in J}L_i=\sum_{i\in J}r(1+\varepsilon_i)-\dim\cD_J(E,F)\ge r|J|+r\varepsilon(J)-r\varepsilon(J)=r|J|.\qedhere
\]
\end{proof}

\subsection{Normalised solutions}

\begin{definition}\label{def:solution}
Let $(E,F)$ be a pair of complex matrices supported on $(A,B)$. A pair $(P,Q)$ of complex $m\times m$ matrices is a \emph{normalised solution} for $(E,F)$ if $P$ is supported on $A$, $Q$ is supported on $B$,
\[
PF=QE,
\]
the matrix $P$ is invertible, and $P_{ii}=I_r$ for every $i\in V$.
\end{definition}

To find a normalised solution we have to choose, for every $i\in V$, the $r$ rows of $(P,Q)$ in block row $i$ from the space $L_i$, in such a way that the rows of $P$ are linearly independent. For this we use the following theorem of Rado~\cite{Rado} on independent transversals, which we state for subsets of a vector space.

\begin{theorem}\label{thm:rado}
Let $\Lambda_1,\dots,\Lambda_p$ be finite subsets of a vector space. Then there are vectors $\ell_t\in\Lambda_t$ for $t\in[p]$ such that $\ell_1,\dots,\ell_p$ are linearly independent if and only if
\[
\dim\spn\Bigl(\,\bigcup_{t\in T}\Lambda_t\Bigr)\ge|T|\qquad\text{for every } T\subseteq[p].
\]
\end{theorem}

\begin{lemma}\label{lem:solution}
Let $r$ be as in Lemma~\ref{lem:choice}. Then, generically for the pairs $(E,F)$ of complex matrices supported on $(A,B)$, there is a normalised solution for $(E,F)$.
\end{lemma}

\begin{proof}
Let $(E,F)$ be a pair that satisfies the conclusions of Lemma~\ref{lem:generic} and of Corollary~\ref{cor:sum}. We construct a normalised solution for $(E,F)$ in three stages.

\emph{A solution with $P$ invertible.} For every $i\in V$ choose a basis $\Lambda_i$ of $L_i$, and consider the family of the $m$ sets $\Lambda_{(i,a)}=\Lambda_i$ indexed by $(i,a)\in V\times[r]$. Let $T\subseteq V\times[r]$ and let $J$ be the set of all $i\in V$ such that $(i,a)\in T$ for some $a$. Then $|T|\le r|J|$, and the union of the sets $\Lambda_{(i,a)}$ with $(i,a)\in T$ spans $\sum_{i\in J}L_i$, which has dimension at least $r|J|$ by Corollary~\ref{cor:sum}. By Theorem~\ref{thm:rado} there are vectors $\ell_{\alpha}\in L_i$, one for every $i\in V$ and every row $\alpha$ in block row $i$, such that the $m$ vectors $\ell_{\alpha}$ are linearly independent. Let $P'$ and $Q'$ be the matrices with $(P',Q')_{\alpha}=\ell_{\alpha}$ for every row $\alpha$. Then $P'$ is supported on $A$, $Q'$ is supported on $B$, and $P'F=Q'E$. We show that $P'$ is invertible. Let $c\in\CC^{V\times[r]}$ be a row vector with $cP'=0$. Then
\[
\sum_{\alpha}c_{\alpha}\ell_{\alpha}=(cP',cQ')=(0,cQ').
\]
Multiplying by $G$ we get $0=-(cQ')E$, so $cQ'=0$ because $E$ is invertible. Hence $\sum_{\alpha}c_{\alpha}\ell_{\alpha}=0$, and $c=0$ by linear independence.

\emph{A solution with identity diagonal blocks.} Let $Q^{0}$ be the matrix supported on $\Delta$ with diagonal blocks $Q^{0}_{ii}=F_{ii}E_{ii}^{-1}$, and let $Z^{0}=F-Q^{0}E$. The diagonal blocks of $Z^{0}$ are $F_{ii}-F_{ii}E_{ii}^{-1}E_{ii}=0$, and for $i\neq j$ the block $Z^{0}_{ij}=F_{ij}-F_{ii}E_{ii}^{-1}E_{ij}$ vanishes unless $j\in A(i)\cup B(i)$. Since $A\cup B\subseteq C$ by Lemma~\ref{lem:relations}\ref{rel:contain}, we have $Z^{0}\in\cZ$. By Lemma~\ref{lem:generic}\ref{gen:onto} there is $(X,Y)\in\cX$ with $XF-YE=-Z^{0}$. Let $P''=I_m+X$ and $Q''=Q^{0}+Y$. Then $P''$ is supported on $A$, $Q''$ is supported on $B$, $P''_{ii}=I_r$ for every $i\in V$, and
\[
P''F-Q''E=Z^{0}+XF-YE=0.
\]

\emph{Combining the two solutions.} For $t\in\CC$ let $P_t=(1-t)P'+tP''$ and $Q_t=(1-t)Q'+tQ''$. Then $P_t$ is supported on $A$, $Q_t$ is supported on $B$, and $P_tF=Q_tE$. The determinant of $P_t$ is a polynomial in $t$ that does not vanish at $t=0$. For every $i\in V$, the determinant of the diagonal block $(P_t)_{ii}$ is a polynomial in $t$ that takes the value $1$ at $t=1$. Hence we can choose $t$ such that $P_t$ and all its diagonal blocks are invertible. Let $\Psi$ be the matrix supported on $\Delta$ with diagonal blocks $\Psi_{ii}=((P_t)_{ii})^{-1}$, and let $P=\Psi P_t$ and $Q=\Psi Q_t$. Multiplication by $\Psi$ on the left replaces every block $X_{ij}$ of a matrix $X$ by $\Psi_{ii}X_{ij}$, so it preserves the supports. Therefore $P$ is supported on $A$, $Q$ is supported on $B$, $PF=QE$, the matrix $P$ is invertible, and $P_{ii}=I_r$ for every $i\in V$. Thus $(P,Q)$ is a normalised solution for $(E,F)$.
\end{proof}

\section{An alternating form and the proof of \texorpdfstring{Theorem~\ref{thm:main}}{the main theorem}}\label{sec:trace}

Throughout this section $r$ is the integer given by Lemma~\ref{lem:choice}, $m=nr$, and all matrices are complex $m\times m$ matrices with rows and columns indexed by $V\times[r]$. We write $M_m$ for the space of all these matrices, so that $\dim M_m=m^{2}$. We use repeatedly that $\tr(XY)=\tr(YX)$, so that the factors of a product may be permuted cyclically inside a trace.

\subsection{The trace pairing}

The bilinear form $(R,Z)\mapsto\tr(RZ)$ on $M_m$ is nondegenerate. Indeed, if $R$ has a nonzero entry in position $(\alpha,\beta)$ and $Z$ is the matrix whose only nonzero entry is a $1$ in position $(\beta,\alpha)$, then $\tr(RZ)\neq 0$. Recall that $\cZ$ is the space of matrices supported on $\Co$, and let
\[
\cR=\{R\in M_m:\ \tr(RZ)=0 \text{ for every } Z\in\cZ\}.
\]
Since the pairing is nondegenerate,
\[
\dim\cR=m^{2}-\dim\cZ.
\]

\subsection{An alternating form on pairs of matrices}

Let $\cV=M_m\times M_m$, a complex vector space of dimension $2m^{2}$. We define a bilinear form $\omega$ on $\cV$ by
\[
\omega\bigl((X,Y),(X',Y')\bigr)=\tr(XY'-YX').
\]
This is the standard symplectic form on $M_m\times M_m$. We only need the following two properties. The form $\omega$ is alternating, that is, $\omega(z,z)=\tr(XY-YX)=0$ for every $z=(X,Y)\in\cV$. Consequently $\omega(z,z')=-\omega(z',z)$ for all $z,z'\in\cV$. Moreover, $\omega$ is nondegenerate, because $\omega((X,Y),(0,Y'))=\tr(XY')$ and $\omega((X,Y),(X',0))=-\tr(YX')$, and the trace pairing is nondegenerate.

For a subspace $\cW$ of $\cV$ let
\[
\cW^{\perp}=\{z\in\cV:\ \omega(z,z')=0 \text{ for every } z'\in\cW\},
\]
and let $\rk(\cW)$ be the rank of the restriction of $\omega$ to $\cW$, that is, the rank of the matrix $(\omega(z_a,z_b))_{a,b}$ for a basis $z_1,\dots,z_k$ of $\cW$. This rank does not depend on the choice of the basis. The following facts are standard. We include the short proofs for completeness.

\begin{lemma}\label{lem:forms}
Let $\cW$ be a subspace of $\cV$.
\begin{enumerate}[label=\textup{(\roman*)}]
\item\label{form:rank} $\rk(\cW)=\dim\cW-\dim(\cW\cap\cW^{\perp})$.
\item\label{form:perp} $\dim\cW^{\perp}=2m^{2}-\dim\cW$ and $(\cW^{\perp})^{\perp}=\cW$.
\item\label{form:mono} If $\cW'$ is a subspace of $\cW$, then $\rk(\cW')\le\rk(\cW)$.
\item\label{form:pull} Let $f\colon\mathcal{U}\to\cV$ be a linear map from a finite-dimensional complex vector space $\mathcal{U}$. Then the bilinear form $(u,u')\mapsto\omega(f(u),f(u'))$ on $\mathcal{U}$ has rank $\rk(f(\mathcal{U}))$.
\item\label{form:add} If $\cW=\cW_1+\cW_2$ for subspaces $\cW_1$ and $\cW_2$ with $\cW_2\subseteq\cW^{\perp}$, then $\rk(\cW)=\rk(\cW_1)$.
\end{enumerate}
\end{lemma}

\begin{proof}
\ref{form:rank} The matrix $(\omega(z_a,z_b))_{a,b}$ is the matrix of the linear map from $\cW$ to its dual space that sends $z$ to the functional $z'\mapsto\omega(z,z')$. The kernel of this map is $\cW\cap\cW^{\perp}$.

\ref{form:perp} Consider the linear map from $\cV$ to the dual space of $\cW$ that sends $z$ to the functional $z'\mapsto\omega(z,z')$ on $\cW$. Its kernel is $\cW^{\perp}$. It is onto, because $\omega$ is nondegenerate, so that every linear functional on $\cV$ has the form $z'\mapsto\omega(z,z')$, and because every linear functional on $\cW$ extends to $\cV$. Hence $\dim\cW^{\perp}=2m^{2}-\dim\cW$. Applying this to $\cW^{\perp}$ we get $\dim(\cW^{\perp})^{\perp}=\dim\cW$, and $\cW\subseteq(\cW^{\perp})^{\perp}$ since $\omega(z,z')=-\omega(z',z)$.

\ref{form:mono} Extend a basis of $\cW'$ to a basis of $\cW$. The matrix of $\omega$ for the basis of $\cW'$ is a submatrix of the matrix for the basis of $\cW$.

\ref{form:pull} Choose a basis $u_1,\dots,u_k$ of $\mathcal{U}$ such that $u_{t+1},\dots,u_k$ is a basis of the kernel of $f$. Then $f(u_1),\dots,f(u_t)$ is a basis of $f(\mathcal{U})$. The matrix of the form $(u,u')\mapsto\omega(f(u),f(u'))$ for the basis $u_1,\dots,u_k$ has the matrix $(\omega(f(u_a),f(u_b)))_{a,b\le t}$ in its first $t$ rows and columns, and all its other entries are zero.

\ref{form:add} Let $z=z_1+z_2$ and $z'=z_1'+z_2'$ with $z_1,z_1'\in\cW_1$ and $z_2,z_2'\in\cW_2$. Since $z_2$ and $z_2'$ belong to $\cW^{\perp}$ and $z_1$ and $z'$ belong to $\cW$,
\[
\omega(z,z')=\omega(z_1,z_1')+\omega(z_1,z_2')+\omega(z_2,z')=\omega(z_1,z_1').
\]
We apply \ref{form:pull} to the map $f\colon\cW_1\times\cW_2\to\cV$, $f(z_1,z_2)=z_1+z_2$, whose image is $\cW$. By the displayed identity, the form in \ref{form:pull} sends $((z_1,z_2),(z_1',z_2'))$ to $\omega(z_1,z_1')$. For a basis of $\cW_1\times\cW_2$ that consists of the pairs $(z,0)$ and $(0,z')$, where $z$ and $z'$ run through bases of $\cW_1$ and $\cW_2$, the matrix of this form consists of the matrix of $\omega$ for the basis of $\cW_1$ and of zeros. Hence its rank is $\rk(\cW_1)$.
\end{proof}

For $P,Q\in M_m$ we define a bilinear form $\Omega_{P,Q}$ on $\cR$ by
\[
\Omega_{P,Q}(R,R')=\tr(RPR'Q-RQR'P).
\]

\begin{lemma}\label{lem:leftright}
Let $P,Q\in M_m$. Then each of the subspaces $\{(RP,RQ):R\in\cR\}$ and $\{(PR,QR):R\in\cR\}$ of $\cV$ has rank equal to the rank of $\Omega_{P,Q}$.
\end{lemma}

\begin{proof}
For $R,R'\in\cR$ we have
\[
\omega\bigl((RP,RQ),(R'P,R'Q)\bigr)=\tr(RPR'Q-RQR'P)=\Omega_{P,Q}(R,R'),
\]
and, moving the first factor of each product to the end,
\[
\omega\bigl((PR,QR),(PR',QR')\bigr)=\tr(PRQR'-QRPR')=\tr(RQR'P-RPR'Q)=-\Omega_{P,Q}(R,R').
\]
The lemma follows from Lemma~\ref{lem:forms}\ref{form:pull}, applied to the maps $R\mapsto(RP,RQ)$ and $R\mapsto(PR,QR)$ from $\cR$ to $\cV$.
\end{proof}

Let $\rho$ be the maximum of the rank of $\Omega_{P,Q}$ over all pairs $(P,Q)$ of complex matrices supported on $(A,B)$. We claim that, generically for the pairs $(E,F)$ supported on $(A,B)$, the rank of $\Omega_{E,F}$ equals $\rho$. This is trivial if $\rho=0$. Let $\rho>0$, and fix a basis $R_1,\dots,R_k$ of $\cR$. The entries $\Omega_{E,F}(R_a,R_b)$ of the matrix of $\Omega_{E,F}$ are polynomials in the free entries of $(E,F)$. For a pair at which the rank $\rho$ is attained, some $\rho\times\rho$ submatrix of this matrix has nonzero determinant. The determinant of the same submatrix is therefore a nonzero polynomial in the free entries, and the rank of $\Omega_{E,F}$ is $\rho$ whenever this polynomial does not vanish.

By this claim and by Lemmas~\ref{lem:generic} and~\ref{lem:solution}, there is a pair $(E,F)$ of complex matrices supported on $(A,B)$ with the following four properties. We fix such a pair for the rest of the proof.
\begin{enumerate}[label=\textup{(E\arabic*)}]
\item\label{E:inv} The matrix $E$ is invertible.
\item\label{E:onto} The map $\Phi\colon\cX\to\cZ$, $\Phi(X,Y)=XF-YE$, is onto, so that $\dim\ker\Phi=\dim\cX-\dim\cZ$.
\item\label{E:sol} There is a normalised solution for $(E,F)$.
\item\label{E:rho} The rank of $\Omega_{E,F}$ is $\rho$.
\end{enumerate}

\subsection{The kernel of \texorpdfstring{$\Phi$}{Phi}}

The next lemma is the place where the condition $A\cap B^{\T}=\Delta$ enters the linear algebra, through Lemma~\ref{lem:relations}\ref{rel:noloop}. It shows that every element of the kernel of $\Phi$ is obtained from a normalised solution through multiplication on the left by a matrix in $\cR$.

\begin{lemma}\label{lem:kernel}
Let $(P,Q)$ be a normalised solution for $(E,F)$ and let $(X,Y)\in\ker\Phi$. Then $XP^{-1}\in\cR$.
\end{lemma}

\begin{proof}
Consider the following subspaces of $\cV$:
\[
\cY=\{(RP,RQ):\ R\in\cR\},\qquad\cW=\cX+\cY,\qquad\cW'=\{(ER,FR):\ R\in\cR\}.
\]

\emph{Orthogonality.} We show that $\cX\subseteq\cW^{\perp}$ and $\cW'\subseteq\cW^{\perp}$. For this we verify four identities, in which $(X,Y)$ and $(X',Y')$ are arbitrary elements of $\cX$ and $R,R'\in\cR$.

First, $XY'$ is supported on $\Ao\Bo$ and $YX'$ is supported on $\Bo\Ao$. Both relations are contained in $\Co$ by Lemma~\ref{lem:relations}\ref{rel:noloop}, so these two matrices have trace zero and
\[
\omega\bigl((X,Y),(X',Y')\bigr)=\tr(XY')-\tr(YX')=0.
\]
Secondly, $PY$ is supported on $A\Bo$ and $QX$ is supported on $B\Ao$, so $PY-QX\in\cZ$ by Lemma~\ref{lem:relations}\ref{rel:noloop}. By the definition of $\cR$,
\[
\omega\bigl((RP,RQ),(X,Y)\bigr)=\tr\bigl(R(PY-QX)\bigr)=0.
\]
Thirdly, $XF-YE=\Phi(X,Y)\in\cZ$, and hence
\[
\omega\bigl((X,Y),(ER,FR)\bigr)=\tr\bigl((XF-YE)R\bigr)=\tr\bigl(R(XF-YE)\bigr)=0.
\]
Finally, since $PF=QE$,
\[
\omega\bigl((RP,RQ),(ER',FR')\bigr)=\tr\bigl(R(PF-QE)R'\bigr)=0.
\]
The first two identities show that every element of $\cX$ is orthogonal to $\cX$ and to $\cY$, so $\cX\subseteq\cW^{\perp}$. The last two identities show that every element of $\cW'$ is orthogonal to $\cX$ and to $\cY$, so $\cW'\subseteq\cW^{\perp}$.

\emph{Comparison of ranks.} Since $\cW=\cY+\cX$ and $\cX\subseteq\cW^{\perp}$, Lemma~\ref{lem:forms}\ref{form:add} and Lemma~\ref{lem:leftright} give
\[
\rk(\cW)=\rk(\cY)=\rank\Omega_{P,Q}\le\rho,
\]
where the inequality holds because $(P,Q)$ is supported on $(A,B)$. On the other hand, by Lemma~\ref{lem:leftright} and by \ref{E:rho}, $\rk(\cW')=\rank\Omega_{E,F}=\rho$. Since $\cW'\subseteq\cW^{\perp}$, Lemma~\ref{lem:forms}\ref{form:mono} gives $\rho\le\rk(\cW^{\perp})$. Hence
\[
\rk(\cW)\le\rk(\cW^{\perp}).
\]
By Lemma~\ref{lem:forms}\ref{form:rank} and~\ref{form:perp}, we have $\rk(\cW)=\dim\cW-\dim(\cW\cap\cW^{\perp})$ and $\rk(\cW^{\perp})=\dim\cW^{\perp}-\dim(\cW^{\perp}\cap\cW)$. Therefore $\dim\cW\le\dim\cW^{\perp}=2m^{2}-\dim\cW$, that is,
\[
\dim\cW\le m^{2}.
\]

\emph{The kernel.} Since $P$ is invertible, the map $R\mapsto(RP,RQ)$ is injective, so $\dim\cY=\dim\cR=m^{2}-\dim\cZ$. Hence
\[
\dim(\cX\cap\cY)=\dim\cX+\dim\cY-\dim\cW\ \ge\ \dim\cX+m^{2}-\dim\cZ-m^{2}=\dim\cX-\dim\cZ.
\]
Every pair $(RP,RQ)\in\cX\cap\cY$ belongs to the kernel of $\Phi$, because $(RP)F-(RQ)E=R(PF-QE)=0$. By \ref{E:onto}, the kernel of $\Phi$ has dimension $\dim\cX-\dim\cZ$. Therefore $\cX\cap\cY=\ker\Phi$. In particular, $(X,Y)=(RP,RQ)$ for some $R\in\cR$, and $XP^{-1}=R\in\cR$.
\end{proof}

\subsection{Completion of the proof}

\begin{proof}[Proof of Theorem~\ref{thm:main}]
We retain the assumptions and notation established in Sections~\ref{sec:minimal}, \ref{sec:matrices} and~\ref{sec:trace}, and show that they lead to a contradiction.

\emph{Solutions supported on one row.} Let $i\in V$ and let $\alpha$ be a row in block row $i$. Consider the pairs $(X,Y)\in\cX$ such that all rows of $X$ and $Y$ other than the row $\alpha$ are zero. They form a space of dimension $r(|A(i)|-1)+r(|B(i)|-1)$. For such a pair, $\Phi(X,Y)$ vanishes outside the row $\alpha$, and its row $\alpha$ is supported on $\Co(i)$, so $\Phi$ maps this space into a space of dimension $r(|C(i)|-1)$. The difference of the two dimensions is $r\varepsilon_i>0$. Hence there is a nonzero pair $(X^{\alpha},Y^{\alpha})\in\ker\Phi$ all of whose rows other than the row $\alpha$ are zero. We have $X^{\alpha}\neq 0$, since otherwise $Y^{\alpha}E=0$ and then $Y^{\alpha}=0$ by \ref{E:inv}. Let $x^{\alpha}\in\CC^{V\times[r]}$ be the row $\alpha$ of $X^{\alpha}$, so that $x^{\alpha}\neq 0$. We fix such a pair $(X^{\alpha},Y^{\alpha})$ for every row $\alpha\in V\times[r]$.

Each of the $m$ sets $\{z:\ x^{\alpha}z=0\}$ is a proper subspace of the space of column vectors with coordinates indexed by $V\times[r]$, and a complex vector space is not a union of finitely many proper subspaces. Hence we can fix a column vector $z$ such that
\[
x^{\alpha}z\neq 0\qquad\text{for every row } \alpha\in V\times[r].
\]
In particular $z\neq 0$.

\emph{Changing one row.} Let $(P,Q)$ be a normalised solution for $(E,F)$, let $\alpha$ be a row, and let $\lambda\in\CC$. We claim that
\[
(P+\lambda X^{\alpha},\,Q+\lambda Y^{\alpha}) \text{ is again a normalised solution for } (E,F).
\]
Since $X^{\alpha}$ is supported on $\Ao$ and $Y^{\alpha}$ is supported on $\Bo$, the matrix $P+\lambda X^{\alpha}$ is supported on $A$, the matrix $Q+\lambda Y^{\alpha}$ is supported on $B$, and the diagonal blocks of $P+\lambda X^{\alpha}$ are those of $P$. Moreover, $(P+\lambda X^{\alpha})F-(Q+\lambda Y^{\alpha})E=\lambda(X^{\alpha}F-Y^{\alpha}E)=0$. It remains to show that $P+\lambda X^{\alpha}$ is invertible. Let $R=X^{\alpha}P^{-1}$. By Lemma~\ref{lem:kernel}, $R\in\cR$. The matrix $P-I_m$ is supported on $\Ao$, because $P$ is supported on $A$ and $P_{ii}=I_r$ for every $i\in V$. As $\Ao\subseteq\Co$ by Lemma~\ref{lem:relations}\ref{rel:contain}, we have $P-I_m\in\cZ$, and therefore $\tr(R(P-I_m))=0$. Since $X^{\alpha}$ is supported on $\Ao$, it has trace zero. Hence
\[
\tr R=\tr(RP)-\tr\bigl(R(P-I_m)\bigr)=\tr X^{\alpha}=0.
\]
All rows of $R=X^{\alpha}P^{-1}$ other than the row $\alpha$ are zero, so $\tr R$ is the entry $R_{\alpha\alpha}$, and thus $R_{\alpha\alpha}=0$. The rows of $R^{2}$ other than the row $\alpha$ are zero, and the row $\alpha$ of $R^{2}$ is $R_{\alpha\alpha}$ times the row $\alpha$ of $R$. Hence $R^{2}=0$, and $(I_m+\lambda R)(I_m-\lambda R)=I_m$. It follows that
\[
P+\lambda X^{\alpha}=(I_m+\lambda R)P
\]
is invertible, which proves the claim.

\emph{The contradiction.} Let $\alpha_1,\dots,\alpha_m$ be the rows in $V\times[r]$ in some order. By \ref{E:sol} there is a normalised solution $(P_0,Q_0)$ for $(E,F)$. For $t=1,\dots,m$ we define
\[
P_t=P_{t-1}+\lambda_tX^{\alpha_t},\qquad Q_t=Q_{t-1}+\lambda_tY^{\alpha_t},\qquad\text{where}\qquad\lambda_t=-\frac{(P_{t-1}z)_{\alpha_t}}{x^{\alpha_t}z}.
\]
By the claim, $(P_t,Q_t)$ is a normalised solution for $(E,F)$ for every $t$. The matrices $P_t$ and $P_{t-1}$ differ only in the row $\alpha_t$. Hence the coordinates of $P_tz$ and $P_{t-1}z$ agree outside $\alpha_t$, while
\[
(P_tz)_{\alpha_t}=(P_{t-1}z)_{\alpha_t}+\lambda_t\,x^{\alpha_t}z=0.
\]
By induction on $t$, the coordinates of $P_tz$ at $\alpha_1,\dots,\alpha_t$ are zero. In particular $P_mz=0$. This is impossible, because $P_m$ is invertible and $z\neq 0$. This contradiction rules out the minimal counterexample $(A,B)$ and completes the proof of Theorem~\ref{thm:main}.
\end{proof}

\section{Concluding remarks}\label{sec:remarks}

Sullivan's survey~\cite{Sul} contains a second conjecture that compares second out-neighbourhoods with in-degrees: every oriented graph has a vertex $v$ with $d^{++}(v)+d^{+}(v)\ge 2d^{-}(v)$; see also~\cite{LL,LS1,LS2}. A Sullivan vertex $v$ with $d^{+}(v)\ge d^{-}(v)$ has this property, but Theorem~\ref{thm:sullivan} gives no information on $d^{+}(v)$. It remains an interesting question whether this conjecture follows from Theorem~\ref{thm:main} for a suitable choice of $A$ and $B$, or whether the methods developed here can be adapted to prove it.

Our proof of Theorem~\ref{thm:main} depends on linear algebra, and the block size $r$ in Lemma~\ref{lem:choice} is very large. For $A=B$, a short proof was found in~\cite{BCCT}. Finding a shorter proof of Theorem~\ref{thm:main} for two distinct relations, or even a shorter proof of Theorem~\ref{thm:sullivan}, remains an appealing problem.

\section*{Acknowledgements}

This work was supported by the National Natural Science Foundation of China (Grant No. 12522117) and the Fundamental and Interdisciplinary Disciplines Breakthrough Plan of the Ministry of Education of China (Grant No. JYB2025XDXM207).

\section*{Artificial intelligence use declaration}

OpenAI's Codex assisted in developing the proofs, in checking the arguments and in preparing the manuscript, and Claude (Anthropic) assisted in checking the arguments and in revising the text. The authors take full responsibility for the results.

\end{document}